\documentclass[11pt,reqno,a4paper]{amsart}
\usepackage[T1]{fontenc}
\usepackage{lmodern}
\usepackage{amsmath,amssymb,amsthm,mathtools}
\usepackage{booktabs}
\usepackage{capt-of}
\usepackage[left=29mm,right=29mm,top=28mm,bottom=29mm]{geometry}
\usepackage[hidelinks]{hyperref}

\numberwithin{equation}{section}
\newtheorem{theorem}{Theorem}[section]
\newtheorem{lemma}[theorem]{Lemma}
\newtheorem{proposition}[theorem]{Proposition}
\newtheorem{corollary}[theorem]{Corollary}
\theoremstyle{remark}
\newtheorem{remark}[theorem]{Remark}
\newcommand{\D}{\mathbb D}
\newcommand{\T}{\mathbb T}
\newcommand{\A}{\mathcal A}
\newcommand{\Sclass}{\mathcal S}
\newcommand{\St}{\mathcal S^*}
\newcommand{\Pclass}{\mathcal P}
\newcommand{\Kzero}{\mathcal K_0}
\newcommand{\Rea}{\operatorname{Re}}
\newcommand{\Ima}{\operatorname{Im}}
\newcommand{\dd}{\,d}
\newcommand{\CR}{\mathcal{CR}^{+}}

\title[The fourth logarithmic coefficient in $\mathcal K_0$]{The sharp fourth logarithmic coefficient of close-to-convex functions with argument zero}
\author{Vasudevarao Allu}
\address{Vasudevarao Allu\newline Department of Mathematics, School of Basic Sciences,\newline Indian Institute of Technology Bhubaneswar, Odisha, India}

\email{avrao@iitbbs.ac.in}
\date{}

\newcommand{\Var}{\operatorname{Var}}
\newcommand{\ex}{\mathbb E}
\newcommand{\cB}{\mathcal B}
\newcommand{\ip}{\mathrm i}
\hypersetup{pdftitle={The sharp fourth logarithmic coefficient of close-to-convex functions with argument zero},pdfauthor={Vasudevarao Allu}}
\begin{document}
\begin{abstract}
Let $\Kzero$ denote the class of close-to-convex functions with argument
zero in the unit disk. We establish the sharp bound
$|\gamma_4|\leq0.368902118631934\ldots$ for the fourth logarithmic
coefficient of functions in $\Kzero$. The exact constant is a quadratic
expression in a root of a cubic equation. Equality forces the starlike
comparison function to be a rotation of the Koebe function. We determine
all extremal functions and the exact variability region of $\gamma_4$.
A Herglotz moment identity reduces the problem to two quartic inequalities,
proved directly by positive definite quadratic forms. An independent
proof using exact Bernstein coefficients is also given.
\end{abstract}
\maketitle

\section{Introduction and statement of the main result}

We begin by recalling the relevant classes of univalent functions and the
known estimates for their logarithmic coefficients. Our aim is to determine
the exact fourth logarithmic coefficient bound for the whole class of
close-to-convex functions with argument zero, as well as its equality cases.

Let $\A$ denote the class of functions $f$ analytic in the unit disk
$\D=\{z\in\mathbb C:|z|<1\}$ and normalized by $f(0)=0=f'(0)-1$.
Thus, each $f\in\A$ has the representation
\begin{equation}\label{series}
 f(z)=z+\sum_{n=2}^{\infty}a_nz^n.
\end{equation}
We denote by $\Sclass$ the class of univalent functions in $\A$ and by
$\St$ the subclass of $\Sclass$ consisting of functions starlike with
respect to the origin. It is well-known that $g\in\A$ belongs to $\St$ if,
and only if, $\Rea\{zg'(z)/g(z)\}>0$ in $\D$.

For a given $g\in\St$, let $\Kzero(g)$ be the class of functions $f\in\A$
satisfying
\begin{equation}\label{defK}
 \Rea\left\{\frac{zf'(z)}{g(z)}\right\}>0,\qquad z\in\D.
\end{equation}
Here and in the sequel, quotients having a removable singularity at the
origin are understood to have their limiting values there. The class
$\Kzero=\bigcup_{g\in\St}\Kzero(g)$ is called the class of close-to-convex
functions with argument zero. We recall that every close-to-convex function
is univalent in $\D$ (see \cite{Duren}). We shall be particularly interested
in the case when $g$ is the Koebe function $k(z)=z/(1-z)^2$. Following
\cite{AV18}, we write
\begin{equation}\label{CR}
 \CR=\Kzero(k)
 =\{f\in\A:\Rea\{(1-z)^2f'(z)\}>0,\ z\in\D\}.
\end{equation}

For $f\in\Sclass$, the logarithmic coefficients $\gamma_n=\gamma_n(f)$
are defined by
\begin{equation}\label{log}
 \log\frac{f(z)}z=2\sum_{n=1}^{\infty}\gamma_n z^n,\qquad z\in\D,
\end{equation}
where the branch of the logarithm is chosen so that $\log 1=0$.
The Milin inequalities, proved by de Branges \cite{deBranges}, give
upper bounds for weighted sums of $|\gamma_n|^2$. Here we are concerned
with sharp estimates for the individual coefficients.

If $f\in\St$, then on differentiating \eqref{log} we obtain
\[
 \frac{zf'(z)}{f(z)}=1+2\sum_{n=1}^{\infty}n\gamma_n z^n.
\]
The Carath\'eodory coefficient estimate gives $|\gamma_n|\leq 1/n$,
and equality holds for $k$. Girela \cite{Girela} showed that, for each
$n\geq2$, there exists a close-to-convex function for which
$|\gamma_n|>1/n$. Thus, even when the comparison function is starlike, an
estimate for $\gamma_n(g)$ alone does not settle the corresponding
problem for $f$.

An important contribution to the study of the individual logarithmic
coefficients of close-to-convex functions was made by Thomas
\cite{Thomas}, who obtained the estimate $|\gamma_3|\leq7/12$ for
functions in $\Kzero$ under the additional assumption that the second
coefficient $b_2$ of the associated starlike function
$g(z)=z+b_2z^2+\cdots$ is real. The estimate was asserted to be sharp.
In subsequent joint work with Md. Firoz Ali \cite[Section~2]{AV18},
the present author pointed out a difficulty with the proposed extremal
function: the coefficient conditions required for equality are not
admissible. Indeed, writing $zf'(z)=g(z)p(z)$, where
$p(z)=1+\sum_{j\geq1}c_jz^j$ has positive real part in $\D$,
the proposed equality case in \cite[p.~1686]{Thomas} requires
$c_1=0$ and $c_2=c_3=2$. By the Herglotz representation, there exists a
probability measure $\mu$ on the unit circle $\T=\{\zeta\in\mathbb C:
|\zeta|=1\}$ such that
$c_j=2\int_{\T}\zeta^j\dd\mu(\zeta)$. From $c_2=2$ it follows that
\[
 \int_{\T}|1-\zeta^2|^2\dd\mu(\zeta)=2-\Rea c_2=0.
\]
Consequently, $\mu$ is supported on $\{-1,1\}$, and hence
$c_3=c_1=0$, contrary to $c_3=2$.

More importantly, in \cite[Theorem~2.1]{AV18}, published online on
October 5, 2017, and appearing in the 2018 volume of the
\emph{Proceedings of the American Mathematical Society}, Ali and
Vasudevarao established the improved estimate
\[
 |\gamma_3|\leq\frac{3+4\sqrt2}{18}
 =0.480936\ldots<\frac{7}{12}\qquad(f\in\Kzero).
\]
The improvement holds for the entire class $\Kzero$, without any
restriction on $b_2$, and in particular establishes that Thomas's
estimate is not sharp even in the subclass considered in \cite{Thomas}.
For $f\in\CR$ with $1\leq a_2\leq2$, they also proved
\cite[Theorem~2.2]{AV18} that
\[
 |\gamma_3|\leq\frac{28+19\sqrt{19}}{243},
\]
and the estimate is sharp. This development highlights the importance of
establishing not only a good upper estimate but also the admissibility of
its equality case. Related results for functions close-to-convex with respect to odd starlike functions and for
other subclasses were obtained in \cite{AV17,KV18}. More recently, Futa,
Jastrz\k{e}bska and Zaprawa \cite{FJZ23} considered the third and fourth
logarithmic coefficients for four subclasses of $\Kzero$. In particular,
their Theorem~8 gives $|\gamma_4|\leq 0.5027\ldots$ for $f\in\CR$.

It is natural to ask whether the largest value of $|\gamma_4|$ in
$\Kzero$ can be attained by a function in $\CR$. We answer this question
in the affirmative. In particular, the sharp estimate obtained here for
the full class $\Kzero$ improves the above bound for its subclass $\CR$.
The equality case gives a stronger conclusion of a geometric nature.
For an extremal function, every starlike comparison function $g$ in
\eqref{defK} is necessarily a rotation of the Koebe function. Furthermore,
the variability region of the fourth logarithmic coefficient is determined
exactly.

For convenience, put
\begin{align}
 P(s)&=1765s^3-2745s^2-5089s+957,\label{P}\\
 R(s)&=\frac{8825s^4-18300s^3-50890s^2+19140s+149401}{409600}.
 \label{R}
\end{align}
We denote by $\alpha$ the unique zero of $P$ in $(0,1)$. The uniqueness
of this zero will also follow from Lemma~\ref{onevar}.

We are now in a position to state our main result. The following theorem
determines the exact upper bound of $|\gamma_4|$ for functions in $\Kzero$,
without imposing any additional conditions on the Taylor coefficients
of $f$ or those of the associated starlike function. It also gives an
explicit extremal function and characterizes all functions attaining the
bound.

\begin{theorem}\label{main}
Let $f\in\Kzero$ be given by \eqref{series} and let $\gamma_n$ be defined
by \eqref{log}. Then
\begin{equation}\label{mainbound}
 |\gamma_4|\leq M_4:=
 \frac{418861+3210\alpha-89795\alpha^2}{1129600}
 =0.368902118631934\ldots\,.
\end{equation}
Here $\alpha$ is the unique root in $(0,1)$ of $P(\alpha)=0$, with
$P$ given by \eqref{P}. The estimate is sharp. Equality holds if,
and only if, $f(z)=\overline\eta f_*(\eta z)$ for some $|\eta|=1$, where
\begin{equation}\label{fstar}
 f_*(z)=\int_0^z\frac{p_*(\zeta)}{(1-\zeta)^2}\dd\zeta
\end{equation}
and
\begin{equation}\label{pstar}
 p_*(z)=w_+\frac{1+z}{1-z}
       +w_-\frac{1-z}{1+z}
       +w\frac{1-z^2}{1-2tz+z^2}.
\end{equation}
Here the constants are given by
\begin{align}
 \beta&=\frac{735\alpha^2-530\alpha+207}{640},
 & t&=\frac{5\alpha-3}{16},\label{parameters}\\
 w&=\frac{1-\beta}{2(1-t^2)},
 & w_\pm&=\frac{1-w\pm(\alpha-wt)}{2}.\label{masses}
\end{align}
\end{theorem}

A noteworthy consequence of Theorem~\ref{main} is that restricting the
comparison function to the Koebe function does not change the sharp
constant. In fact, the equality case determines the comparison function
up to rotation, as stated in the following corollary.

\begin{corollary}\label{koebe}
The following identity holds:
\begin{equation}\label{maxclasses}
 \max_{f\in\Kzero}|\gamma_4(f)|
 =\max_{f\in\CR}|\gamma_4(f)|=M_4.
\end{equation}
Moreover, if $f\in\Kzero(g)$ attains equality in \eqref{mainbound}, then
$g$ is a rotation of the Koebe function.
\end{corollary}

The preceding results determine the largest possible modulus of the
fourth logarithmic coefficient. It is also natural to ask which complex
values of this coefficient occur within that bound. The following
corollary determines its entire variability region.

\begin{corollary}\label{variability}
The variability region of the fourth logarithmic coefficient is
\begin{equation}\label{region}
 \{\gamma_4(f): f\in\Kzero\}=\{w\in\mathbb C:|w|\leq M_4\}.
\end{equation}
Every point on the boundary is attained by a rotation of $f_*$.
\end{corollary}

We shall prove in Section~\ref{construction} that $f_*\in\CR$.
Although $k$ occurs in \eqref{fstar} as the comparison function,
$\gamma_4(k)=1/4$, which is strictly smaller than $M_4$.

The proof proceeds as follows. We first obtain an identity which retains
the dependence between the third and fourth coefficients of a
Carath\'eodory function. Its equality condition suggests the particular
choice of $p_*$ in \eqref{pstar}. We then allow both Carath\'eodory
functions associated with \eqref{defK} to vary and reduce the upper
estimate to two inequalities in four real variables. We give a direct
algebraic proof of these inequalities in Section~\ref{polysection},
including the matrix and coefficient estimates. Section~\ref{certificate}
contains an independent proof using exact Bernstein subdivision.
The equality cases and Corollaries~\ref{koebe} and~\ref{variability}
are treated in Section~\ref{equality}.

\section{Preliminary results}\label{prelim}

In this section we establish an identity for two successive Herglotz
moments, derive a coefficient formula for $\gamma_4$, and examine the
real polynomial that determines the sharp constant. These results will
be used both to construct an extremal function and to prove the upper
estimate.

Let $\Pclass$ denote the class of analytic functions $p$ in $\D$ such
that $p(0)=1$ and $\Rea p(z)>0$ in $\D$. In view of the Herglotz
representation theorem \cite{Duren}, for each $p\in\Pclass$ there is
a probability measure $\mu$ on $\T=\{\xi\in\mathbb C:|\xi|=1\}$ such that
\begin{equation}\label{herglotz}
 p(z)=\int_{\T}\frac{1+\xi z}{1-\xi z}\dd\mu(\xi)
     =1+2\sum_{n=1}^\infty m_n z^n,\qquad
 m_n=\int_{\T}\xi^n\dd\mu(\xi).
\end{equation}
Conversely, every such measure gives a function in $\Pclass$, since
\[
 \Rea\frac{1+\xi z}{1-\xi z}
 =\frac{1-|z|^2}{|1-\xi z|^2}>0\qquad(\xi\in\T,\ z\in\D).
\]
We use the moments $m_n$ in order to avoid the factor $2$ in the
coefficient estimates. In particular, $|m_n|\leq1$.

In order to make use of the dependence between the third and fourth
moments, it is convenient to express a certain real linear combination
of them in terms of a variance. If $V$ is a real-valued square integrable function on $\T$, we write
$\ex_\mu V=\int_{\T}V\dd\mu$ and
$\Var_\mu V=\ex_\mu(V-\ex_\mu V)^2$.

The following identity provides the desired estimate while retaining the
information needed to discuss its equality case.

\begin{lemma}\label{moment}
Let $m_j$ be given by \eqref{herglotz}, $C\in\mathbb C$ and $\lambda>0$.
For $\xi=e^{\ip\theta}$, put
\begin{equation}\label{V}
 V_{C,\lambda}(\xi)=\sin2\theta+
                  \frac{\Ima(Ce^{\ip\theta})}{2\lambda}.
\end{equation}
Then
\begin{align}
 \Rea(Cm_3+\lambda m_4)
 &=\lambda+\Rea(C\overline{m_1})
    +\frac{|C|^2-\Rea(C^2m_2)}{4\lambda}\notag\\
 &\quad-2\lambda\left(\Ima m_2+
             \frac{\Ima(Cm_1)}{2\lambda}\right)^2
       -2\lambda\Var_\mu V_{C,\lambda}.\label{variance}
\end{align}
Consequently, the expression obtained by omitting the last term in
\eqref{variance} is an upper bound. Equality holds if, and only if,
$V_{C,\lambda}$ is constant on the support of $\mu$.
\end{lemma}

\begin{proof}
For $\xi=e^{\ip\theta}$ we have
$\xi^3-\overline\xi=2\ip\xi\sin2\theta$ and
$\Rea(\xi^4)=1-2\sin^22\theta$. Writing
$S=\sin2\theta$ and $U=\Ima(C\xi)$, we obtain
\begin{align*}
 \Rea(Cm_3+\lambda m_4)
 &=\lambda+\Rea(C\overline{m_1})-2\ex_\mu(SU)-2\lambda\ex_\mu S^2\\
 &=\lambda+\Rea(C\overline{m_1})
    +\frac{\ex_\mu U^2}{2\lambda}
    -2\lambda\ex_\mu\left(S+\frac{U}{2\lambda}\right)^2.
\end{align*}
Since $2(\Ima w)^2=|w|^2-\Rea(w^2)$, we have
\[
 2\ex_\mu U^2=|C|^2-\Rea(C^2m_2),\qquad
 \ex_\mu S=\Ima m_2,\qquad \ex_\mu U=\Ima(Cm_1).
\]
Substitution of these values and the identity
$\ex_\mu V^2=(\ex_\mu V)^2+\Var_\mu V$ give \eqref{variance}.
The variance vanishes precisely when $V_{C,\lambda}$ is constant
$\mu$-almost everywhere. Continuity gives the assertion on the support.
\end{proof}

When $m_1,m_2$ and $C$ are real, $\ex_\mu V_{C,\lambda}=0$.
Thus equality in Lemma~\ref{moment} requires
\begin{equation}\label{zeros}
 2\sin\theta\left(\cos\theta+\frac{C}{4\lambda}\right)=0
 \qquad(e^{\ip\theta}\in\operatorname{supp}\mu).
\end{equation}
This observation will be useful in determining the extremal function.

We next express the fourth logarithmic coefficient in terms of the two
Carath\'eodory functions naturally associated with a function in $\Kzero$.
Let $f\in\Kzero$. By \eqref{defK}, there exist $g\in\St$ and
$p,q\in\Pclass$ such that
\begin{equation}\label{factor}
 zf'(z)=g(z)p(z),\qquad zg'(z)=g(z)q(z).
\end{equation}
We write
\begin{equation}\label{pq}
 \begin{aligned}
 p(z)&=1+2az+2bz^2+2cz^3+2dz^4+\cdots,\\
 q(z)&=1+2xz+2yz^2+2uz^3+2vz^4+\cdots .
 \end{aligned}
\end{equation}
Let $\mu$ and $\nu$ be the measures of $p$ and $q$, respectively, in
\eqref{herglotz}. Thus $(a,b,c,d)$ and $(x,y,u,v)$ are two sets of
moments. The letters $a,b,c,d$ without subscripts will always refer to
the moments of $\mu$.

The next lemma gives an explicit expression for $\gamma_4$ in which the
third and fourth moments of each measure occur linearly. This particular
form allows us to apply Lemma~\ref{moment} without losing the equality
conditions.

\begin{lemma}\label{identity}
For $f\in\Kzero$ given by \eqref{series}, we have
\begin{equation}\label{gamma}
 \gamma_4=H(a,b,x,y)+Cc+Du+\frac d5+\frac v{20},
 \qquad C=\frac{3x-5a}{20},\quad D=\frac{a+x}{20},
\end{equation}
where
\begin{align}
 H(a,b,x,y)
 &=-\frac{a^4}{8}+\frac{a^3x}{6}
 -\frac{a^2x^2}{36}-\frac{ax^3}{90}-\frac{x^4}{360}\notag\\
 &\quad+\left(\frac{a^2}{3}-\frac{5ax}{18}+\frac{x^2}{90}\right)b
 +\left(-\frac{a^2}{12}+\frac{ax}{90}+\frac{x^2}{180}\right)y\notag\\
 &\quad-\frac{b^2}{9}+\frac{4by}{45}+\frac{y^2}{45}.\label{H}
\end{align}
\end{lemma}

\begin{proof}
Put $g(z)/z=\sum_{n=0}^\infty G_nz^n$, where $G_0=1$. A comparison of
the coefficients in the second identity of \eqref{factor} gives
\[
 nG_n=2\sum_{j=1}^n m_j(\nu)G_{n-j},\qquad n\geq1,
\]
where $m_j(\nu)=\int_{\T}\xi^j\dd\nu(\xi)$. In particular,
\begin{align*}
 G_1&=2x,\qquad G_2=y+2x^2,\\
 G_3&=\frac{2}{3}(xG_2+yG_1+u)=\frac{2u}{3}+2xy+\frac{4x^3}{3},\\
 G_4&=\frac12(xG_3+yG_2+uG_1+v)
     =\frac v2+\frac{4xu}{3}+\frac{y^2}{2}+2x^2y+\frac{2x^4}{3}.
\end{align*}
Using the first identity of \eqref{factor}, we obtain
\begin{equation}\label{an}
 \begin{aligned}
 a_2&=a+x,\\
 3a_3&=G_2+2aG_1+2b,\\
 4a_4&=G_3+2aG_2+2bG_1+2c,\\
 5a_5&=G_4+2aG_3+2bG_2+2cG_1+2d.
 \end{aligned}
\end{equation}
On the other hand, if $h(z)=f(z)/z-1$, comparison of the coefficients
of $z^4$ in $h-h^2/2+h^3/3-h^4/4$ and \eqref{log} yields
\begin{equation}\label{fourth}
 2\gamma_4=a_5-a_2a_4+a_2^2a_3-\frac12a_3^2-\frac14a_2^4.
\end{equation}
In fact, the coefficients of $z^4$ in $h^2,h^3,h^4$ are
$2a_2a_4+a_3^2$, $3a_2^2a_3$ and $a_2^4$, respectively.

For clarity, let $s=a+x$ and put
\begin{align*}
 L_2&=y+2x^2+4ax+2b,\\
 L_3&=2xy+\frac43x^3+2a(y+2x^2)+4bx,\\
 L_4&=\frac12y^2+2x^2y+\frac23x^4
      +2a\left(2xy+\frac43x^3\right)+2b(y+2x^2).
\end{align*}
Then $3a_3=L_2$, $4a_4=L_3+2u/3+2c$ and
$5a_5=L_4+4su/3+4xc+2d+v/2$. Substituting in \eqref{fourth},
we see that the coefficients of $c$ and $u$ in $\gamma_4$ are
\[
 \frac{2x}{5}-\frac{s}{4}=\frac{3x-5a}{20},
 \qquad
 \frac{2s}{15}-\frac{s}{12}=\frac{s}{20},
\]
respectively. The terms independent of $c,d,u,v$ are
\[
 \frac{L_4}{10}-\frac{sL_3}{8}
       +\frac{s^2L_2}{6}-\frac{L_2^2}{36}-\frac{s^4}{8}.
\]
Collecting the terms according to the powers of $b$ and $y$ gives
\eqref{H}, which completes the proof.
\end{proof}

The extremal problem will eventually reduce to the maximization of the
one-variable polynomial $R$. We first establish the location and
uniqueness of its maximum, together with a useful rational lower bound.

\begin{lemma}\label{onevar}
The polynomial $R$ given by \eqref{R} attains its maximum on $[-1,1]$
only at $\alpha$. Moreover,
\begin{equation}\label{gap}
 \frac{1736}{10000}<\alpha<\frac{1737}{10000},
 \qquad R(\alpha)>\frac{3689}{10000}.
\end{equation}
\end{lemma}
\begin{proof}
Since $20480R'(s)=P(s)$, it suffices to locate the zeros of $P$.
The values of $P$ at $-2,-1,0,1,2,3$ are, respectively,
$-13965,1536,957,-5112,-6081,8640$. There is a zero in each of
$(-2,-1),(0,1),(2,3)$, and these account for all three zeros.
It follows that $R$ is strictly increasing on $[-1,\alpha]$ and
strictly decreasing on $[\alpha,1]$. For the more precise enclosure,
we have
\[
 P\left(\frac{217}{1250}\right)=\frac{22550739}{390625000}>0,
 \qquad
 P\left(\frac{1737}{10000}\right)=-\frac{106107448791}{200000000000}<0.
\]
Finally,
\[
 R\left(\frac{217}{1250}\right)-\frac{3689}{10000}
 =\frac{84744724113}{40000000000000000}>0.
\]
This proves \eqref{gap}.
\end{proof}

\begin{remark}
Polynomial division gives the identity
\begin{equation}\label{simplification}
 R(s)=\frac{418861+3210s-89795s^2}{1129600}
       +\frac{(353s-183)P(s)}{28917760}.
\end{equation}
On setting $s=\alpha$, we obtain $R(\alpha)=M_4$ in the simpler
form stated in Theorem~\ref{main}. In fact, $M_4$ is irrational.
The reduction of $P$ modulo $13$ is $10s^3-2s^2-6s+8$.
Its values at $0,1,\ldots,12$ modulo $13$ are, respectively,
$8,10,3,8,7,8,6,9,12,10,11,10,2$. Thus $P$ has no linear factor
modulo $13$ and is irreducible over $\mathbb Q$. If $M_4$ were
rational, \eqref{mainbound} would give a quadratic equation over
$\mathbb Q$ satisfied by $\alpha$, contrary to the irreducibility of
$P$. Consequently, an ordinary rational fraction cannot represent
the sharp constant exactly.

For completeness, we justify the decimal value in \eqref{mainbound}.
Put
\[
 l=\frac{17360981382506487864}{10^{20}},\qquad
 r=l+\frac1{10^{20}}.
\]
Integer substitution gives $P(l)>0>P(r)$, whence $l<\alpha<r$.
Since both endpoints are positive, define
\[
 Q(x,y)=\frac{8825x^4-18300y^3-50890y^2+19140x+149401}{409600}.
\]
Termwise comparison gives
\[
 \frac{368902118631934}{10^{15}}<Q(l,r)
 \leq R(\alpha)\leq Q(r,l)<\frac{368902118631935}{10^{15}}.
\]
These rational inequalities give the decimal value stated in
Theorem~\ref{main}.
\end{remark}

\section{Determination of the extremal function}\label{construction}

In this section we construct the extremal function in
Theorem~\ref{main}. We first explain how its parameters arise from the
equality conditions of Lemma~\ref{moment}, and then prove that the
corresponding Herglotz measure is a probability measure. For this
purpose only, take $g=k$
in \eqref{factor}. Then $q(z)=(1+z)/(1-z)$ and $x=y=u=v=1$.
If $a$ and $b$ are real, \eqref{zeros} with $C=(3-5a)/20$ and
$\lambda=1/5$ suggests that the two points $1,-1$ and a pair of conjugate
points on $\T$ be considered. We shall see in Section~\ref{equality}
that equality in the general case forces precisely this choice.

Let $-1<r<1$ and let $\theta_r=\arccos r$. Consider a probability measure
having masses $w_+,w_-,w/2,w/2$ at $1,-1,e^{\ip\theta_r},e^{-\ip\theta_r}$,
respectively. Denote its first two moments by $s$ and $B$. Since
$w_++w_-=1-w$, we obtain
\begin{equation}\label{mom12}
 s=w_+-w_-+wr,\qquad B=1-2w(1-r^2).
\end{equation}
In particular, the masses are uniquely determined by $s,B,r$ and are
given by
\begin{equation}\label{genweights}
 w=\frac{1-B}{2(1-r^2)},\qquad
 w_\pm=\frac{1-w\pm(s-wr)}2.
\end{equation}
The remaining two moments which occur in Lemma~\ref{identity} are
\begin{equation}\label{mom34}
 \begin{aligned}
 c&=w_+-w_-+w(4r^3-3r)=s-2r(1-B),\\
 d&=1-w+w(8r^4-8r^2+1)=1-4r^2(1-B).
 \end{aligned}
\end{equation}
Write
\[
 \beta(s)=\frac{735s^2-530s+207}{640},\qquad
 \tau(s)=\frac{5s-3}{16}.
\]
In this notation $\beta=\beta(\alpha)$ and $t=\tau(\alpha)$.
Substitution of \eqref{mom34} into \eqref{gamma} shows that the terms
involving $r$ are
\[
 (1-B)\left(\frac{5s-3}{10}r-\frac45r^2\right)
 =\frac45(1-B)\bigl(\tau(s)^2-(r-\tau(s))^2\bigr).
\]
After completing this square, the terms which remain are
\begin{align*}
 &-\frac{B^2}{9}+\frac{735s^2-530s+207}{2880}B
       +\frac{-360s^4+480s^3-815s^2+306s+1017}{2880}\\
 &\hspace{25mm}=R(s)-\frac19\bigl(B-\beta(s)\bigr)^2 .
\end{align*}
Consequently, for the function determined by this measure and $g=k$,
\begin{equation}\label{direct}
 \gamma_4=R(s)-\frac{(B-\beta(s))^2}{9}
                  -\frac45(1-B)(r-\tau(s))^2.
\end{equation}
Here $\gamma_4$ is real. Formula \eqref{direct} motivates the choice
$s=\alpha$, $B=\beta$, $r=t$. It remains to verify that this choice
gives nonnegative masses.

Since $\beta'(s)=(1470s-530)/640<0$ on the interval in \eqref{gap},
substitution of its endpoints gives
\[
 \frac{214}{1000}<\beta<\frac{215}{1000},\qquad
 -\frac{134}{1000}<t<-\frac{133}{1000}.
\]
It follows from \eqref{masses} that
\[
 \frac{399}{1000}<
 \frac{785/1000}{2(1-(133/1000)^2)}
 <w<
 \frac{786/1000}{2(1-(134/1000)^2)}
 <\frac{401}{1000}.
\]
In particular,
$|\alpha-wt|<174/1000+(401/1000)(134/1000)<1-w$.
Thus $w_+>0$, $w_->0$ and $w_++w_-+w=1$.

Let $\theta_0=\arccos t$ and denote the corresponding probability
measure by
\begin{equation}\label{mustar}
 \mu_*=w_+\delta_1+w_-\delta_{-1}
        +\frac{w}{2}\bigl(\delta_{e^{\ip\theta_0}}+
                             \delta_{e^{-\ip\theta_0}}\bigr),
\end{equation}
where $\delta_\xi$ denotes the unit point mass at $\xi$. Since
\[
 \frac12\left(\frac{1+e^{\ip\theta_0}z}{1-e^{\ip\theta_0}z}
             +\frac{1+e^{-\ip\theta_0}z}{1-e^{-\ip\theta_0}z}\right)
       =\frac{1-z^2}{1-2tz+z^2},
\]
its Herglotz transform is $p_*$ given by \eqref{pstar}. In particular,
$p_*\in\Pclass$. The function $f_*$ in \eqref{fstar} satisfies
$f_*(0)=0$, $f_*'(0)=1$ and $(1-z)^2f_*'(z)=p_*(z)$.
Hence $f_*\in\CR$ and, by \eqref{direct},
\begin{equation}\label{attain}
 \gamma_4(f_*)=R(\alpha).
\end{equation}
This proves the required lower estimate for the maximum. We emphasize
that the preceding calculation is confined to a special family. We next
prove that \eqref{attain} gives the largest possible modulus when $g$
and $p$ are both arbitrary.

\section{Reduction of the general problem}\label{reduction}

We now consider an arbitrary function in $\Kzero$, without restricting
the associated starlike function. By exploiting the rotational symmetry
and the moment identities established earlier, we reduce the original
coefficient problem to the maximization of two real quartic polynomials
over a compact region in $\mathbb R^4$.

Let $f\in\Kzero$ and fix a representation \eqref{factor}. For
$\eta\in\T$, set $f_\eta(z)=\overline\eta f(\eta z)$ and
$g_\eta(z)=\overline\eta g(\eta z)$. Then
\[
 zf_\eta'(z)=g_\eta(z)p(\eta z),\qquad
 zg_\eta'(z)=g_\eta(z)q(\eta z),\qquad
 \gamma_n(f_\eta)=\eta^n\gamma_n(f).
\]
If $\gamma_4(f)=0$, the assertion follows at once. Otherwise, we may
choose $\eta$ so that $\eta^4\gamma_4(f)=|\gamma_4(f)|$.
There are still four choices of $\eta$, differing by fourth roots of
unity. Moreover, $f(z)\mapsto\overline{f(\bar z)}$ conjugates the
Taylor coefficients, the logarithmic coefficients and both sets of
moments. By a rotation through a multiple of $\pi/2$ followed, if
necessary, by conjugation, we may therefore arrange that the first
moment $x$ of $\nu$ lies in the closed sector $0\leq\arg x\leq\pi/4$
when $x\ne0$. These operations preserve the value of the normalized
$\gamma_4$.

We continue to denote the transformed functions and their moments by
the same letters. Put
\begin{equation}\label{parts}
 a=A+\ip I,\quad b=B+\ip J,\quad x=X+\ip K,\quad y=Y+\ip L,
\end{equation}
where the eight letters on the right are real. We have thus obtained
\begin{equation}\label{Omega}
 (A,I,X,K)\in\Omega
  :=\{(A,I,X,K)\in\mathbb R^4:A^2+I^2\leq1,\ X^2+K^2\leq1,\ 0\leq K\leq X\}.
\end{equation}
This includes $x=0$. In particular, the normalization does not require
either $a$ or $x$ to be real.

Having chosen this normalization, we can eliminate the higher moments
from the upper estimate without imposing additional restrictions on the
lower moments. Apply Lemma~\ref{moment} to $\mu$ with the pair $(C,1/5)$ and to
$\nu$ with the pair $(D,1/20)$, where $C,D$ are given by \eqref{gamma}.
Since $\gamma_4$ is now real and nonnegative, Lemma~\ref{identity}
gives the exact relation
\begin{equation}\label{exactF}
 |\gamma_4|=F-\frac25\Var_\mu V_{C,1/5}
              -\frac1{10}\Var_\nu V_{D,1/20},
\end{equation}
where
\begin{align}
 F={}&\frac14+\Rea(H+C\bar a+D\bar x)\notag\\
 &+\frac54\bigl(|C|^2-\Rea(C^2b)\bigr)
   +5\bigl(|D|^2-\Rea(D^2y)\bigr)\notag\\
 &-\frac25\left(J+\frac52\Ima(Ca)\right)^2
   -\frac1{10}\left(L+10\Ima(Dx)\right)^2.\label{F}
\end{align}
The advantage of \eqref{exactF} is that $F$ involves only the first
two moments of each measure. We retain both variance terms in order
to discuss the case of equality.

The next step is to exploit the quadratic dependence of $F$ on the second
moments. To exhibit the dependence of $F$ on $B,J,L$, put
\begin{align*}
 N_B&=735(A^2-I^2)-530(AX-IK)-49(X^2-K^2)+256Y,\\
 N_J&=705AI-167(AK+IX)+49KX,\\
 N_L&=69AI-31(AK+IX)-67KX.
\end{align*}
Let $F_0$ denote the value of $F$ at $B=J=L=0$, with the other
variables fixed. We claim that
\begin{align}
 F={}&F_0-\frac{B^2}{9}+\frac{N_B\,B}{2880}
       -\frac{13J^2}{45}+\frac{(N_J-128L)J}{1440}
       -\frac{11L^2}{90}+\frac{N_L\,L}{360}.\label{quadratic}
\end{align}
To verify this, consider the terms in \eqref{H} which are quadratic
in $b$ and $y$. Their real part is
\[
 -\frac{B^2-J^2}{9}+\frac4{45}(BY-JL)+\frac{Y^2-L^2}{45}.
\]
Adding $-2J^2/5-L^2/10$ from the last line of \eqref{F} gives the
quadratic terms in \eqref{quadratic}, including the mixed term
$-4JL/45$. For the remaining terms, put
\[
 E_b=\frac{a^2}{3}-\frac{5ax}{18}+\frac{x^2}{90}-\frac54 C^2,
 \qquad
 E_y=-\frac{a^2}{12}+\frac{ax}{90}+\frac{x^2}{180}-5D^2.
\]
The coefficients of $B,J,L$, apart from the mixed term just found,
are respectively
\[
 \Rea E_b+\frac{4Y}{45},\qquad
 -\Ima E_b-2\Ima(Ca),\qquad -\Ima E_y-2\Ima(Dx).
\]
Using \eqref{parts} and \eqref{gamma} in these expressions gives
$N_B/2880$, $N_J/1440$ and $N_L/360$, respectively.

Define
\begin{equation}\label{bstars}
 \begin{aligned}
 B_*&=\frac{N_B}{640},\qquad J_*(L)=\frac{N_J-128L}{832},\\
 L_*&=\frac{121AI-71(AK+IX)-199KX}{240}.
 \end{aligned}
\end{equation}
Completing the squares in $B$ and $J$ first gives
\begin{align*}
 F={}&F_0+\frac{N_B^2}{3686400}
     +\frac{(N_J-128L)^2}{2396160}
     -\frac{11L^2}{90}+\frac{N_L\,L}{360}\\
 &-\frac{(B-B_*)^2}{9}-\frac{13}{45}\bigl(J-J_*(L)\bigr)^2.
\end{align*}
In the first line the coefficient of $L^2$ is
$128^2/2396160-11/90=-3/26$, and that of $L$ is
$N_L/360-256N_J/2396160=3L_*/13$. Thus
\begin{equation}\label{loss}
 G-F=\frac{(B-B_*)^2}{9}+\frac{13}{45}\bigl(J-J_*(L)\bigr)^2
                   +\frac3{26}(L-L_*)^2,
\end{equation}
where
\begin{equation}\label{G}
 G=G(A,I,X,K,Y)=F_0+\frac{N_B^2}{3686400}
                +\frac{N_J^2}{2396160}+\frac{3L_*^2}{26}.
\end{equation}
It follows from \eqref{exactF} and \eqref{loss} that $|\gamma_4|\leq G$.
These identities also explain why we may complete the three squares
without first describing the joint range of $B,J,L$. The construction
in Section~\ref{construction} provides admissible moments at the point
where all three squares vanish.

It remains to eliminate the real part $Y$ of the second moment of $\nu$.
The elementary variance inequalities give precisely the interval needed
for this purpose. Since $X=\ex_\nu\cos\theta$, $K=\ex_\nu\sin\theta$ and
$Y=\ex_\nu\cos2\theta$, we have
\begin{align*}
 Y-(2X^2-1)&=2\Var_\nu(\cos\theta)\geq0,\\
 (1-2K^2)-Y&=2\Var_\nu(\sin\theta)\geq0.
\end{align*}
Consequently, $Y_-\leq Y\leq Y_+$, where
\begin{equation}\label{yends}
 Y_-=2X^2-1,\qquad Y_+=1-2K^2.
\end{equation}
In \eqref{G} the terms of $F_0$ containing $Y$ are
$Y^2/45+(\Rea E_y)Y$. The only other contribution comes from
$N_B^2/3686400$. Hence, on writing $G_0=G(A,I,X,K,0)$, we obtain
\begin{equation}\label{gY}
 G=G_0+
 \frac{5(A^2-I^2)-70(AX-IK)-11(X^2-K^2)}{800}\,Y+\frac{Y^2}{25}.
\end{equation}
In particular, $G$ is strictly convex in $Y$. Put
\begin{equation}\label{T}
 T_\pm(A,I,X,K)=G(A,I,X,K,Y_\pm).
\end{equation}
If $Y_-<Y_+$, let $\rho=(Y-Y_-)/(Y_+-Y_-)$. By \eqref{gY},
\[
 G=(1-\rho)T_-+\rho T_+
          -\frac{(Y-Y_-)(Y_+-Y)}{25}.
\]
If $Y_-=Y_+$, then $G=T_-=T_+$. In either case we have proved
\begin{equation}\label{reduce}
 |\gamma_4|\leq F\leq G\leq\max\{T_+,T_-\},\qquad (A,I,X,K)\in\Omega.
\end{equation}

\section{The maximum of the two polynomials}\label{polysection}

The reduction in Section~\ref{reduction} brings us to the principal
algebraic inequality of the paper. We determine the maximum of both
polynomials over $\Omega$ by means of positive definite quadratic forms,
and obtain a quantitative estimate that also characterizes the
maximizing point. To this end, we first express the two polynomials in
\eqref{T} in a convenient form. Put
\begin{align}
 W_0(A,X)&=356352-188160A^2+53760AX+94464X^2\notag\\
 &\quad+26475A^4-54900A^3X+35490A^2X^2
          +3660AX^3-2613X^4,\notag\\
 W_{20}(A,X)&=-203520+84374A^2-56948AX-14986X^2,\notag\\
 W_{11}(A,X)&=268800-56948A^2-280104AX-38068X^2,\label{Wparts}\\
 W_{02}(A,X)&=-68352-30346A^2+176972AX+28502X^2,\notag\\
 W_4(I,K)&=26475I^4-54900I^3K+50850I^2K^2
                     -211380IK^3+160203K^4.\notag
\end{align}
On substituting the values in \eqref{yends} into \eqref{gY} and
collecting the terms according to their degrees in $I,K$, we get
\begin{equation}\label{W}
 \begin{aligned}
 1228800\,T_+(A,I,X,K)={}&W_0(A,X)+I^2W_{20}(A,X)+IKW_{11}(A,X)\\
                       &+K^2W_{02}(A,X)+W_4(I,K),\\
 T_-(A,I,X,K)={}&T_+(I,A,K,X).
 \end{aligned}
\end{equation}
For example, the difference can also be read off directly from
\eqref{gY}, since $Y_+-Y_-=2(1-X^2-K^2)$ and $Y_++Y_-=2(X^2-K^2)$.
It is given by
\begin{equation}\label{diff}
 T_+-T_-=\frac{1-X^2-K^2}{400}
 \bigl[5(A^2-I^2)-70(AX-IK)+53(X^2-K^2)\bigr].
\end{equation}
Thus the two polynomials coincide on $X^2+K^2=1$. In particular,
by \eqref{Wparts} and \eqref{W},
\begin{equation}\label{axis}
 T_\pm(A,0,1,0)=\frac{W_0(A,1)}{1228800}=R(A).
\end{equation}

Since the polynomials agree with $R$ along the indicated real interval,
the point $(\alpha,0,1,0)$ is a natural candidate for their common
maximum. The following proposition establishes that this point is
indeed the unique maximizer over the entire region $\Omega$.

\begin{proposition}\label{max}
For $(A,I,X,K)\in\Omega$, we have
\[
 \max\{T_+(A,I,X,K),T_-(A,I,X,K)\}\leq R(\alpha).
\]
Equality holds if, and only if, $(A,I,X,K)=(\alpha,0,1,0)$.
\end{proposition}

\begin{proof}
We give a direct quadratic-form proof. Put $Z=A-\alpha X$ and
\[
 d_1=1-A^2-I^2,\qquad d_2=1-X^2-K^2,\qquad d_3=X^2-K^2.
\]
All three quantities are nonnegative on $\Omega$. Let
\begin{equation}\label{distance}
 V=Z^2+I^2+K^2+d_2.
\end{equation}
We shall prove the following stronger estimate for either sign:
\begin{equation}\label{strong}
 10^6\bigl(R(\alpha)-T_\pm(A,I,X,K)\bigr)\geq880V.
\end{equation}
We construct quadratic forms in the variables $(Z,I,X,K)$ to estimate
the difference on the left-hand side of \eqref{strong}. Put
\[
 \mathbf b=\begin{pmatrix} I\\K\end{pmatrix},\quad
 \mathbf c=\begin{pmatrix} Z\\X\end{pmatrix},\quad
 \mathbf v=\begin{pmatrix}Z^2\\ZX\\X^2-1\\I^2\\IK\\K^2\end{pmatrix},
 \quad
 \mathbf w=\begin{pmatrix}ZI\\ZK\\XI\\XK\end{pmatrix}.
\]
For a real parameter $s$ let $d_1(s)=1-(Z+sX)^2-I^2$ and define
\begin{align}
 S_\pm(s)={}&34622Z^2+\mathbf b^{\mathsf T}H_1\mathbf b
       +\mathbf v^{\mathsf T}H_2\mathbf v
       +\mathbf w^{\mathsf T}H_3\mathbf w\notag\\
 &+d_1(s)(65181Z^2+\mathbf b^{\mathsf T}H_4\mathbf b)
       +d_3(4428Z^2+\mathbf b^{\mathsf T}H_5\mathbf b)\notag\\
 &+d_2(50498+\mathbf c^{\mathsf T}H_{6,\pm}\mathbf c
                    +\mathbf b^{\mathsf T}H_{7,\pm}\mathbf b).
 \label{Sforms}
\end{align}
We now specify the matrices in \eqref{Sforms} and verify their
positive definiteness after subtracting $1000\operatorname{Id}$.

The common matrices of order two are
\[
 H_1=\begin{pmatrix}56320&-12524\\-12524&7281\end{pmatrix},
 \quad H_4=\begin{pmatrix}55675&-12795\\-12795&7578\end{pmatrix},
 \quad H_5=\begin{pmatrix}24848&-19025\\-19025&30464\end{pmatrix}.
\]
The matrices of order six and four are, respectively,
\[
 H_2=\begin{pmatrix}
 43636&26174&-3858&3763&18200&-5263\\
 26174&41350&370&9283&38023&-7737\\
 -3858&370&28404&848&1116&28383\\
 3763&9283&848&34130&9543&-3747\\
 18200&38023&1116&9543&53863&-15953\\
 -5263&-7737&28383&-3747&-15953&48120
 \end{pmatrix},
\]
\[
 H_3=\begin{pmatrix}
 44666&-7823&11634&21514\\
 -7823&92832&58040&-53591\\
 11634&58040&48632&-29441\\
 21514&-53591&-29441&41025
 \end{pmatrix}.
\]
The remaining matrices, which depend on the sign in $T_\pm$, are
\[
 \begin{aligned}
 H_{6,+}&=\begin{pmatrix}45605&5079\\5079&27451\end{pmatrix},
 & H_{7,+}&=\begin{pmatrix}55325&-82939\\-82939&148029\end{pmatrix},\\
 H_{6,-}&=\begin{pmatrix}58105&-80251\\-80251&129946\end{pmatrix},
 & H_{7,-}&=\begin{pmatrix}42825&4561\\4561&15529\end{pmatrix}.
 \end{aligned}
\]
To check that $H-1000\operatorname{Id}$ is positive definite for
each displayed $H$, write $M=H-1000\operatorname{Id}$ and let
$D_j=\det M_{[1:j,1:j]}$, with $D_0=1$. It suffices to establish
that every ratio $D_j/D_{j-1}$ is positive. For example, elimination
of the first row and column gives the second pivot
$m_{22}-m_{12}^2/m_{11}$, and successive eliminations produce
the later ratios. Equivalently, starting with the matrix $M$,
if the current entries are $m_{ij}^{(j)}$, the pivot is
$m_{jj}^{(j)}$ and the Schur complement on the remaining rows is
given by
\[
 m_{rs}^{(j+1)}=m_{rs}^{(j)}-
     \frac{m_{rj}^{(j)}m_{js}^{(j)}}{m_{jj}^{(j)}}\qquad(r,s>j).
\]
Table~\ref{pivots} gives integer lower bounds for the pivots obtained by
this formula (each entry is the floor of the corresponding rational
number). For $H_1$, for instance, the second ratio is
$6281-12524^2/55320>3445$.
\par\addvspace{4pt}
\noindent\begin{minipage}{\linewidth}
\centering
\small
\setlength{\belowcaptionskip}{0pt}
\setlength{\abovecaptionskip}{0pt}
\setlength{\captionindent}{1pc}
\renewcommand{\arraystretch}{1.08}
\setlength{\tabcolsep}{5pt}
\begin{tabular}{|l|c|}
\hline
Matrix & Lower bounds for the successive pivots\\ \hline
$H_1$ & $55320,3445$\\ \hline
$H_2$ & $42636,24281,26746,30789,15399,10648$\\ \hline
$H_3$ & $43666,90430,4557,1098$\\ \hline
$H_4$ & $54675,3583$\\ \hline
$H_5$ & $23848,14286$\\ \hline
$H_{6,+}$ & $44605,25872$\\ \hline
$H_{7,+}$ & $54325,20404$\\ \hline
$H_{6,-}$ & $57105,16167$\\ \hline
$H_{7,-}$ & $41825,14031$\\ \hline
\end{tabular}
\par\vspace{3pt}
\captionof{table}{Lower bounds for the successive pivots of $H-1000\operatorname{Id}$.}\label{pivots}
\end{minipage}\par\addvspace{4pt}
It follows from Table~\ref{pivots} that all the successive
pivots of every shifted matrix are strictly positive. Thus Sylvester's
criterion gives $H-1000\operatorname{Id}>0$ in every case, not merely
positive semidefiniteness of $H$. In particular, for any vector $\mathbf u$
of the appropriate dimension, $\mathbf u^{\mathsf T}H\mathbf u\geq
1000\|\mathbf u\|^2$. This uniform positivity is what supplies the
quantitative lower bound for the quadratic forms in \eqref{Sforms}.

Since $d_1(\alpha)=d_1$, and $d_1,d_2,d_3$ are nonnegative
on $\Omega$, the established matrix inequalities give
\begin{equation}\label{Spositive}
 S_\pm(\alpha)\geq1000(Z^2+I^2+K^2+d_2)=1000V
 \quad\text{on }\Omega.
\end{equation}

To compare $S_\pm$ with the quartics, define the polynomial
\begin{equation}\label{Eforms}
 E_\pm(s)=10^6\bigl(R(s)-T_\pm(Z+sX,I,X,K)\bigr)-S_\pm(s).
\end{equation}
For a polynomial $Q$ in $(Z,I,X,K)$, let $\|Q\|_1$ denote the sum of
the absolute values of its monomial coefficients. We next establish
an explicit bound for this norm at $s=\alpha$.

Let $q_0=17361/100000$. Since
\[
 P(q_0-10^{-6})=\frac{957468956251737}{200000000000000000}>0,
 \qquad
 P(q_0)=-\frac{219035741007}{200000000000000}<0,
\]
Lemma~\ref{onevar} shows that $q_0-10^{-6}<\alpha<q_0<1/5$.
We first estimate the coefficients of $E_\pm(q_0)$ as defined
in \eqref{Eforms}. To make the comparison explicit, Table~\ref{coefficients}
gives an upper bound on the absolute value of each indicated
coefficient, valid for both signs. The entries are obtained by
substituting $A=Z+q_0X$ into \eqref{W}
and forming $10^6R(q_0)-10^6T_\pm-S_\pm(q_0)$ as in
\eqref{Eforms}. All comparisons involve rational numbers.
\par\addvspace{4pt}
\noindent\begin{minipage}{\linewidth}
\centering
\small
\setlength{\belowcaptionskip}{0pt}
\setlength{\abovecaptionskip}{0pt}
\setlength{\captionindent}{1pc}
\renewcommand{\arraystretch}{1.08}
\setlength{\tabcolsep}{5pt}
\begin{tabular}{|l|c|}
\hline
Monomials & Bound for each coefficient\\ \hline
$1,Z^2,ZX,X^2,I^2,K^2$ & $1$\\ \hline
$IK$ & $2$\\ \hline
$Z^4,Z^3X,ZX^3,X^4$ & $1$\\ \hline
$Z^2X^2$ & $2$\\ \hline
$Z^2I^2,Z^2IK,Z^2K^2,ZXI^2,ZXK^2,X^2I^2,X^2K^2$ & $1$\\ \hline
$ZXIK,X^2IK$ & $2$\\ \hline
$I^4,I^2K^2,IK^3,K^4$ & $1$\\ \hline
$I^3K$ & $2$\\ \hline
\end{tabular}
\par\vspace{3pt}
\captionof{table}{Coefficient-wise bounds for $E_\pm(q_0)$, valid for both signs.}\label{coefficients}
\end{minipage}\par\addvspace{4pt}
The essential conclusion of Table~\ref{coefficients} is that it controls
the entire remainder polynomial, rather than selected values at
particular points. It lists all $26$ monomials allowed by the degree
and the two parities, of which five have bound $2$ and the remaining
ones have bound $1$. Summing these bounds therefore gives
\begin{equation}\label{normq}
 \|E_\pm(q_0)\|_1\leq31.
\end{equation}
In particular, the bound $31$ in \eqref{normq} is small in comparison
with the positivity margin established in Table~\ref{pivots}. It is
this separation that will enable us to absorb the entire remainder
in the positive quadratic-form estimate.

For example, the coefficient of $IK$ in $T_+$ is $268800/1228800$.
At degree two, the terms of $S_\pm(q_0)$ that contribute to $IK$
are twice the off-diagonal entries of $H_1,H_4,H_{7,\pm}$ and the
term arising from $(X^2-1)IK$ in $\mathbf v^{\mathsf T}H_2\mathbf v$.
Thus this coefficient in $E_\pm(q_0)$ can be checked directly
from the displayed matrices. More precisely,
\[
 [IK]E_\pm(q_0)=
 -10^6[IK]T_\pm-2(H_1)_{12}-2(H_4)_{12}
       +2(H_2)_{35}-2(H_{7,\pm})_{12}.
\]
For the minus sign, the degree-two coefficient $[IK]T_-$ is
$53760/1228800$ by \eqref{W}; for the plus sign it is
$268800/1228800$. In both cases the formula gives $-2$.

It remains to pass from the rational point $q_0$ to the algebraic
point $\alpha$. The coefficient norm is submultiplicative.
For $0\leq s\leq1/5$ we have $\|Z+sX\|_1\leq6/5$ and
$|R'(s)|<1$ directly from \eqref{R}. Since $T_\pm$ has degree four
and coefficient norm $1313801/614400<3$ in $(A,I,X,K)$, differentiating
a monomial after substitution of $A=Z+sX$ gives
\[
 \left\|\frac{\partial}{\partial s}T_\pm(Z+sX,I,X,K)\right\|_1
 \leq4(6/5)^3\|T_\pm\|_1<21.
\]
In \eqref{Sforms}, only the factor $d_1(s)$ depends on $s$. Therefore
\[
 \left\|\frac{\partial S_\pm(s)}{\partial s}\right\|_1
 \leq2(6/5)(65181+55675+2\cdot12795+7578)<10^6.
\]
By \eqref{Eforms},
$\|\partial_s E_\pm(s)\|_1<23\cdot 10^6$ on this interval.
Integrating the derivatives of the individual coefficients and
using \eqref{normq}, we obtain
\begin{equation}\label{smallE}
 \|E_\pm(\alpha)\|_1
 \leq\|E_\pm(q_0)\|_1+
       \int_\alpha^{q_0}\|\partial_sE_\pm(s)\|_1\,ds
 <31+23<60.
\end{equation}

The preceding coefficient estimate must be used with some care:
a uniform bound on the values of $E_\pm$ alone would not suffice near
the extremal point. The exact vanishing of the remainder and its first
derivative at that point gives the stronger control needed here. Each monomial in $E_\pm(s)$ has even combined degree in
$(Z,X)$ and in $(I,K)$, as follows from \eqref{W} and
\eqref{Sforms}. In particular, writing $E=E_\pm(\alpha)$, its part
independent of $Z,I,K$ is of the form $c_0+c_2X^2+c_4X^4$.
The part linear in one of $Z,I,K$ is of the form $ZX(e_1+e_3X^2)$.
All remaining monomials contain at least two factors from $Z,I,K$.

By \eqref{axis}, we have $T_\pm(\alpha,0,1,0)=R(\alpha)$ and
$\partial_A T_\pm(\alpha,0,1,0)=R'(\alpha)=0$. The forms in
\eqref{Sforms} vanish at $(Z,I,X,K)=(0,0,1,0)$, as do their first
derivatives with respect to $Z$. Consequently,
\[
 c_0+c_2+c_4=0,\qquad e_1+e_3=0.
\]
The two indicated parts of $E$ can thus be written as
\[
 (1-X^2)(c_0-c_4X^2),\qquad e_1ZX(1-X^2),
\]
respectively. Since $|Z|\leq1+\alpha<6/5$, $|I|,|X|,|K|\leq1$,
and $1-X^2=d_2+K^2$, the modulus of their sum is at most
$2(|c_0|+|c_4|+|e_1|)V$. For any remaining monomial, isolate
two of its factors from $Z,I,K$. The inequality
$2|xy|\leq x^2+y^2$, together with the bound $(6/5)^2<2$ for
the product of the other factors, shows that its modulus is
at most $2(Z^2+I^2+K^2)\leq 2V$. Multiplying by the absolute
values of the corresponding coefficients and adding, we obtain
\[
 |E_\pm(\alpha)|\leq 2\|E_\pm(\alpha)\|_1 V\leq120V.
\]
Combining this with \eqref{Spositive} proves \eqref{strong}.
The proof requires only the explicit matrices, a coefficient
comparison and the elementary inequalities just used. It applies
throughout the feasible region, including its boundary.

If equality holds in the proposition, then $V=0$ by
\eqref{strong}. Hence $Z=I=K=0$ and $X^2=1$. Because
$0\leq K\leq X$, it follows that $X=1$ and $A=\alpha$.
Conversely, the point $(\alpha,0,1,0)$ belongs to $\Omega$ and
gives equality by \eqref{axis}. This completes the proof.
\end{proof}

The quantitative estimate \eqref{strong} also shows that the
maximizer is separated from all other points by a positive
multiple of $V$. For an independent verification of the
polynomial maximum, an alternative proof using Bernstein
polynomials is given in Section~\ref{certificate}.

\section{An alternative proof by Bernstein polynomials}\label{certificate}

In this section we give a second proof of Proposition~\ref{max}, based
on Bernstein polynomials rather than on the matrix estimates of
Section~\ref{polysection}. The essential idea is to combine the
convex-hull property of the Bernstein basis with the geometry of the
quartic polynomials near their common maximizing point.

An upper bound strictly smaller than $R(\alpha)$ cannot hold on a
neighborhood containing the maximizing point. We therefore treat a neighborhood of
$(\alpha,0,1,0)$ by means of monotonicity and strict concavity, keeping
the variable $A$ free, and use the Bernstein basis to bound the
polynomials on the complement. By \eqref{gap}, the rational number
$h=3689/10000$ separates the maximum $R(\alpha)$ from the values that
will be obtained on the complement. This separation avoids approximating
the algebraic maximizer in the course of the proof.

Let
\begin{equation}\label{box}
 \cB_0=\left[\frac1{16},\frac5{16}\right]\times
 \left[-\frac18,\frac18\right]\times
 \left[\frac78,1\right]\times\left[0,\frac18\right],
 \qquad h=\frac{3689}{10000},
\end{equation}
where the coordinates are in the order $(A,I,X,K)$. Let
$\widehat{\cB}_0$ be the projection of $\cB_0$ onto the
$(A,I,K)$-coordinates.

The following lemma isolates the two ingredients required for the
argument. Its derivative estimates describe the behavior near the
maximizing point, whereas its last inequality excludes every point of
$\Omega$ outside the chosen neighborhood.

\begin{lemma}\label{certified}
Let $T$ stand for either $T_+$ or $T_-$ and put
\begin{equation}\label{U}
 U(A,I,K)=T(A,I,1-K^2/2,K).
\end{equation}
Then
\begin{align}
 T_X&>\frac18\quad\text{on }\cB_0,\label{dx}\\
 U_{II}&\leq-\frac7{20},\qquad
 |U_{IK}|\leq\frac9{50},\qquad
 U_{KK}\leq-\frac{11}{100}\quad\text{on }\widehat{\cB}_0.\label{hess}
\end{align}
Further,
\begin{equation}\label{global}
 T<h\qquad\text{on }\Omega\setminus\cB_0.
\end{equation}
\end{lemma}

We establish the assertions of Lemma~\ref{certified} using the
Bernstein representation of a polynomial on a rectangle. To control
the behavior of $T$ near the extremal point, it is sufficient to obtain
bounds for the Bernstein coefficients of $T_X$ and of the three
entries $U_{II},U_{IK},U_{KK}$ of the Hessian of $U$ in the variables
$I,K$. Away from that point, the same representation will give a
finite covering of the relevant region on which a strict upper
bound is valid.

We first recall the elementary facts about the Bernstein basis that
are needed for the proof. Let $S$ be a polynomial in $n$ real variables and let
$\cB=\prod_{j=1}^n[\ell_j,r_j]$, where $\ell_j<r_j$. Write
$S(z)=\sum_{\mathbf m}a_{\mathbf m}z^{\mathbf m}$ in multi-index
notation. The change of variables
$z_j=\ell_j+(r_j-\ell_j)t_j$, $0\leq t_j\leq1$, gives a polynomial
$\sum_{\mathbf k}c_{\mathbf k}t^{\mathbf k}$ with
\begin{equation}\label{affine}
 c_{\mathbf k}=
 \sum_{\mathbf m\geq\mathbf k} a_{\mathbf m}
 \prod_{j=1}^n
 \binom{m_j}{k_j}\ell_j^{m_j-k_j}(r_j-\ell_j)^{k_j}.
\end{equation}
The inequalities between multi-indices are componentwise. We take
$d_j=\deg_{z_j}S$ and set $B_{i,d}(t)=\binom di t^i(1-t)^{d-i}$.
For $0\leq k\leq d$, the identity
\begin{align*}
 \sum_{i=k}^d \frac{\binom ik}{\binom dk} B_{i,d}(t)
 &=t^k\sum_{i=k}^d\binom{d-k}{i-k}t^{i-k}(1-t)^{d-i}=t^k
\end{align*}
follows from the binomial theorem. Applying this identity successively
in each variable, we get
\begin{equation}\label{expansion}
 S(z)=\sum_{\mathbf0\leq\mathbf i\leq\mathbf d}
 b_{\mathbf i}\prod_{j=1}^n B_{i_j,d_j}(t_j),\qquad
 b_{\mathbf i}=\sum_{\mathbf k\leq\mathbf i}c_{\mathbf k}
     \prod_{j=1}^n\frac{\binom{i_j}{k_j}}{\binom{d_j}{k_j}}.
\end{equation}
The products of the basis functions in \eqref{expansion} are
nonnegative and have sum one. Thus
\begin{equation}\label{enclosure}
 \min_{\mathbf i} b_{\mathbf i}\leq S(z)\leq
 \max_{\mathbf i} b_{\mathbf i}\qquad(z\in\cB).
\end{equation}
For further details on multivariate Bernstein forms, see \cite{TG17}.

We apply \eqref{enclosure} first to the derivatives appearing in
\eqref{dx} and \eqref{hess}, in order to obtain the local behavior of
the polynomials. For each choice of $T$ in \eqref{W} we form $U$ as in \eqref{U}.
Writing $X_0=1-K^2/2$ and evaluating all the derivatives of $T$
on the right at $(A,I,X_0,K)$, the chain rule gives
\begin{equation}\label{chain}
 \begin{aligned}
 U_{II}&=T_{II},\qquad U_{IK}=T_{IK}-KT_{IX},\\
 U_{KK}&=T_{KK}-2KT_{XK}+K^2T_{XX}-T_X .
 \end{aligned}
\end{equation}
In particular the term $-T_X$ in $U_{KK}$ is needed, since
$d^2X_0/dK^2=-1$. We use \eqref{affine} and \eqref{expansion}
on $\cB_0$ for $T_X$ and on $\widehat{\cB}_0$ for the three
derivatives of $U$. The multidegrees in the respective variable
orders $(A,I,X,K)$ and $(A,I,K)$ are given in Table~\ref{multidegrees}.
\par\addvspace{4pt}
\noindent\begin{minipage}{\linewidth}
\centering
\small
\setlength{\belowcaptionskip}{0pt}
\setlength{\abovecaptionskip}{0pt}
\setlength{\captionindent}{1pc}
\renewcommand{\arraystretch}{1.08}
\begin{tabular}{|c|c|c|c|c|}
\hline
$S$ & $T_X$ & $U_{II}$ & $U_{IK}$ & $U_{KK}$\\ \hline
$\mathbf d$ & $(3,2,3,2)$ & $(2,2,4)$ & $(2,2,4)$ & $(3,2,6)$\\ \hline
\end{tabular}
\par\vspace{3pt}
\captionof{table}{Multidegrees of the derivative polynomials in the local Bernstein estimates.}\label{multidegrees}
\end{minipage}\par\addvspace{4pt}
Table~\ref{multidegrees} determines the exact number of coefficients
that must be considered: $4\cdot3\cdot4\cdot3=144$ for $T_X$, $45$ for
each of $U_{II}$ and $U_{IK}$, and $84$ for $U_{KK}$. Thus the local
inequalities reduce to comparisons of explicitly bounded finite
families of rational numbers. In particular, no sampling of points
in the rectangles is involved. Let $b_{\min}(S)$ and $b_{\max}(S)$
denote the least and greatest coefficients in \eqref{expansion} on
the specified rectangle. Direct substitution of \eqref{Wparts},
\eqref{W} and \eqref{chain} into \eqref{affine} and \eqref{expansion}
gives the exact extrema displayed in Table~\ref{derivativebounds}.
For instance, when $S=(T_+)_X$, the coefficient with multi-index
$(0,2,0,1)$ is obtained from \eqref{expansion} as
\begin{align*}
 b_{(0,2,0,1)}
 &=\sum_{j=0}^2 c_{(0,j,0,0)}
       +\frac12\sum_{j=0}^2 c_{(0,j,0,1)}\\
 &=\frac{2211283}{16777216}-\frac{168251}{314572800}
  =\frac{165173221}{1258291200}.
\end{align*}
Here the two sums follow from \eqref{affine} with $A=1/16$,
$X=7/8$, $I=-1/8+t/4$ and $K=v/8$, by collecting the
coefficients of $t^j$ and $t^jv$, respectively.
The remaining comparisons in the table follow from the same formula.
\par\addvspace{4pt}
\noindent\begin{minipage}{\linewidth}
\centering
\small
\setlength{\belowcaptionskip}{0pt}
\setlength{\abovecaptionskip}{0pt}
\setlength{\captionindent}{1pc}
\renewcommand{\arraystretch}{1.30}
\setlength{\tabcolsep}{4pt}
\begin{tabular}{|l|c|c|}
\hline
Quantity & $T=T_+$ & $T=T_-$\\ \hline
$b_{\min}(T_X)$ & $165173221/1258291200$ & $50172733/251658240$\\ \hline
$b_{\max}(U_{II})$ & $-588798951/1677721600$ & $-588801511/1677721600$\\ \hline
$b_{\min}(U_{IK})$ & $169734273/1677721600$ & $169834113/1677721600$\\ \hline
$b_{\max}(U_{IK})$ & $919793/5242880$ & $919793/5242880$\\ \hline
$b_{\max}(U_{KK})$ & $-4924140821/42949672960$ & $-23966041449/214748364800$\\ \hline
\end{tabular}
\par\vspace{3pt}
\captionof{table}{Exact Bernstein coefficient bounds for the derivatives in \eqref{dx} and \eqref{hess}.}\label{derivativebounds}
\end{minipage}\par\addvspace{4pt}
For either sign, comparison of the first row with $1/8$, the second
row with $-7/20$, the third and fourth rows with $-9/50$ and $9/50$,
respectively, and the last row with $-11/100$ gives \eqref{dx}
and \eqref{hess} by \eqref{enclosure}. In particular,
Table~\ref{derivativebounds} shows that $T$ is strictly increasing
in $X$ on $\cB_0$ and that the Hessian of $U$ with respect to $I,K$
has negative diagonal entries and determinant at least
\[
 \frac7{20}\frac{11}{100}-\left(\frac9{50}\right)^2
 =\frac{61}{10000}>0.
\]
Consequently, for each fixed $A$ the function $U$ is strictly concave
in $(I,K)$ on $\widehat{\cB}_0$. This is the reason that the local
maximization reduces to the real polynomial $R(A)$, as we shall show
below.

We next consider the complement of this neighborhood. To prove \eqref{global}, begin with
$\cB^{(0)}=[-1,1]^2\times[0,1]^2$. Both polynomials in \eqref{W}
have multidegree $(4,4,4,4)$. Thus the initial array has $625$
entries. For either sign, \eqref{affine} and \eqref{expansion} give
\begin{equation}\label{initial}
 b_{\min}=-\frac{929}{12800},\qquad
 b_{\max}=\frac{53147}{76800},
 \qquad D_0=88473600,
\end{equation}
where $D_0$ is a common denominator of the entries on the initial
box. Since the initial upper bound exceeds $h$, subdivision is needed.

For fixed indices in all but one coordinate, denote by
$b_0,\ldots,b_d$ the corresponding coefficients in that coordinate.
If the interval is bisected, the polynomials in the local variable $t$
on the two halves are obtained by the substitutions $t/2$ and
$(1+t)/2$. The corresponding coefficients are
\begin{equation}\label{halves}
 b_i^{\rm left}=2^{-i}\sum_{j=0}^i\binom ij b_j,\qquad
 b_i^{\rm right}=2^{-(d-i)}
                       \sum_{j=i}^d\binom{d-i}{j-i}b_j.
\end{equation}
For example, to obtain the first formula one expands
$(1-t/2)^{d-j}=((1-t)+t/2)^{d-j}$ in $B_{j,d}(t/2)$ and uses
$\binom dj\binom{d-j}{i-j}=\binom di\binom ij$. The second follows
by reversing the indices and replacing $t$ by $1-t$.

Equivalently, starting with integers $n_i=Db_i$, set
$n_i^{(0)}=n_i$ and form the successive sums
\[
 n_i^{(r+1)}=n_i^{(r)}+n_{i+1}^{(r)},\qquad
 0\leq i\leq d-r-1,\quad 0\leq r<d.
\]
In view of \eqref{halves}, the numerators on the two halves, with
common denominator $2^dD$, are $2^{d-i}n_0^{(i)}$ and
$2^i n_i^{(d-i)}$, respectively. This is the midpoint de Casteljau
recursion written in integer arithmetic. It is applied to every slice
in the coordinate being bisected. Here $d=4$ at each subdivision, and
the denominator at depth $j$ is $16^jD_0$.

We now show how the midpoint identity produces a covering that
establishes \eqref{global}. For an interval $E=[l,r]$ put
\[
 m(E)=\begin{cases}
 0,&l\leq0\leq r,\\
 \min\{l^2,r^2\},&\text{otherwise}.
 \end{cases}
\]
Let $\cB=E_A\times E_I\times E_X\times E_K$, where
$E_j=[\ell_j,r_j]$. A sufficient condition for $\cB\cap\Omega=\varnothing$
is that at least one of
\begin{equation}\label{empty}
 m(E_A)+m(E_I)>1,\qquad m(E_X)+m(E_K)>1,\qquad \ell_K>r_X
\end{equation}
holds. These tests follow immediately from \eqref{Omega}. The strict
inequalities retain the boundary points of the two disks and of the
sector.

For each of $T_+$ and $T_-$ we construct a family of dyadic
rectangles, beginning with $\mathcal F_0=\{\cB^{(0)}\}$. A rectangle
$\cB$ at depth $j$ has Bernstein coefficients
$b_{\mathbf i}(\cB)=N_{\mathbf i}(\cB)/(16^jD_0)$, where the
numerators are integers determined by \eqref{initial} and
\eqref{halves}. We shall use the following three types of terminal
rectangles, considered in the order indicated:
\begin{enumerate}
 \item a rectangle disjoint from $\Omega$, as certified by one of
 the inequalities in \eqref{empty};
 \item a rectangle contained in $\cB_0$;
 \item a rectangle for which
 \[
  10000\max_{\mathbf i}N_{\mathbf i}(\cB)
       <3689\cdot16^jD_0 .
 \]
 By \eqref{enclosure}, $T(z)<h$ everywhere on such a rectangle.
\end{enumerate}
These three classes are taken to be disjoint: the second excludes
the rectangles already in the first, and the third excludes those
in the first two. Denote their respective families at depth $j$ by
$\mathcal E_j$, $\mathcal L_j$, and $\mathcal M_j$. Write
\[
 \mathcal R_j=\mathcal F_j\setminus
 (\mathcal E_j\cup\mathcal L_j\cup\mathcal M_j).
\]
For every rectangle of $\mathcal R_j$ we bisect a longest side,
choosing the first coordinate in the order $A,I,X,K$ when side
lengths coincide. The family of all such halves is $\mathcal F_{j+1}$;
their coefficient arrays are determined by \eqref{halves}. This
defines the successive families completely by rational operations.

Each parent rectangle is the union of its two halves. Consequently,
an induction on $j$ gives
\begin{equation}\label{covering}
 \cB^{(0)}
 =\bigcup_{\ell=0}^{j}\ \,\bigcup_{\cB\in
           \mathcal E_\ell\cup\mathcal L_\ell\cup\mathcal M_\ell}\cB
   \ \cup\ \bigcup_{\cB\in\mathcal F_{j+1}}\cB .
\end{equation}
In particular, to establish \eqref{global} it is enough to show
that the remaining family becomes empty at some finite depth.

The integer comparisons just described give
$\mathcal F_{30}=\varnothing$ for $T_+$ and
$\mathcal F_{38}=\varnothing$ for $T_-$. The cardinalities of the
families, summed over all levels, are given in Table~\ref{counts}.
The entries are obtained by exact arithmetic using the displayed
initial coefficients and the midpoint identity; a reproducible
certificate of these finite comparisons is supplied as supplementary
material.

\par\addvspace{4pt}
\noindent\begin{minipage}{\linewidth}
\centering
\small
\setlength{\belowcaptionskip}{0pt}
\setlength{\abovecaptionskip}{0pt}
\setlength{\captionindent}{1pc}
\renewcommand{\arraystretch}{1.08}
\setlength{\tabcolsep}{4pt}
\begin{tabular}{|l|r|r|r|r|r|}
\hline
Polynomial & Boxes examined & Greatest depth & Empty & Local & Bounded\\ \hline
$T_+$ & $10\,505$ & 29 & $2\,595$ & 3 & $2\,655$\\ \hline
$T_-$ & $77\,005$ & 37 & $17\,929$ & 6 & $20\,568$\\ \hline
\end{tabular}
\par\vspace{3pt}
\captionof{table}{Subdivision counts for \eqref{global}. The last three columns count terminal boxes.}\label{counts}
\end{minipage}\par\addvspace{4pt}

The conclusion of Table~\ref{counts} is that the complementary region
has been covered by terminal rectangles satisfying the strict bound
$T<h$. Indeed, the remaining families are empty at the stated depths.
More precisely, the largest of the Bernstein upper bounds on the
rectangles in $\bigcup_j\mathcal M_j$, for $T_+$ and $T_-$,
respectively, are
\begin{equation}\label{leafbounds}
 \frac{40560874074457}{109951162777600}\quad\text{and}\quad
 \frac{1946927088546011}{5277655813324800}.
\end{equation}
Both fractions are strictly smaller than $h=3689/10000$ by direct
comparison of integers. Table~\ref{counts} thus gives a finite
covering of the initial rectangle by $5253$ terminal rectangles for
$T_+$ and $38503$ for $T_-$. The identity that the total number of
rectangles considered is twice the number of terminal rectangles
minus one agrees with the binary subdivision. More importantly, the
vanishing of the remaining families gives exhaustion of the initial
rectangle in \eqref{covering}; it is not a conclusion drawn from
values at finitely many sample points.

Now let $z\in\Omega\setminus\cB_0$. In view of \eqref{covering},
$z$ belongs to at least one terminal rectangle. No rectangle in
$\mathcal E_j$ contains $z$, and no rectangle in $\mathcal L_j$
contains it. Hence $z$ belongs to a rectangle in $\mathcal M_j$ for
some $j$. By the third terminal condition and \eqref{enclosure},
$T(z)<h$. This proves \eqref{global} and completes the proof of
Lemma~\ref{certified}.

We now combine the monotonicity and strict concavity near the
maximizing point with the strict bound on the complement. In this way
the four-variable extremal problem reduces to the one-variable
maximization in Lemma~\ref{onevar}.

\begin{proof}[Alternative proof of Proposition~\ref{max}]
Let $(A,I,X,K)\in\Omega\cap\cB_0$. Since $X^2+K^2\leq1$, we have
\[
 X\leq\sqrt{1-K^2}\leq1-\frac{K^2}{2}.
\]
The second inequality follows upon squaring, since the difference of
the squares is $K^4/4$. The segment joining $X$ to $1-K^2/2$ lies in
$[7/8,1]$. Integration of \eqref{dx} along this segment gives
\begin{equation}\label{compare}
 U(A,I,K)-T(A,I,X,K)
 \geq\frac18\left(1-\frac{K^2}{2}-X\right)\geq0.
\end{equation}
We have used the derivative bound on the entire box. The upper endpoint
of the segment need not lie in the disk $X^2+K^2\leq1$.

For fixed $A$, consider the Hessian of $U$ with respect to $I$ and $K$.
By \eqref{hess} its first diagonal entry is negative and its determinant
satisfies
\[
 U_{II}U_{KK}-U_{IK}^2\geq
 \frac7{20}\frac{11}{100}-\left(\frac9{50}\right)^2
 =\frac{61}{10000}>0.
\]
It follows that this Hessian is negative definite throughout the
rectangle under consideration. Both $T_+$ and $T_-$ are unchanged on
replacing $(I,K)$ by $(-I,-K)$, as is seen from \eqref{W} or \eqref{diff}.
The same property holds for $U$. Hence
$U_I(A,0,0)=U_K(A,0,0)=0$.

To include the boundary case $K=0$, put
$\phi(r)=U(A,rI,rK)$ for $0\leq r\leq1$. We have $\phi'(0)=0$, and
if $(I,K)\ne(0,0)$, then
\[
 \phi''(r)=I^2U_{II}(A,rI,rK)+2IKU_{IK}(A,rI,rK)
              +K^2U_{KK}(A,rI,rK)<0.
\]
Thus $\phi(1)-\phi(0)=\int_0^1(1-r)\phi''(r)\dd r<0$ in this case.
Combining \eqref{compare}, \eqref{axis} and Lemma~\ref{onevar}, we obtain
\[
 T(A,I,X,K)\leq U(A,I,K)\leq U(A,0,0)=R(A)\leq R(\alpha).
\]
Equality forces $I=K=0$, then $X=1$ by \eqref{compare}, and finally
$A=\alpha$. Conversely, this point belongs to $\Omega\cap\cB_0$
and gives equality by \eqref{axis}. For the remaining points of $\Omega$,
\eqref{global} and \eqref{gap} give $T<h<R(\alpha)$. This proves the
proposition for both signs.
\end{proof}

The preceding proof illustrates how the local geometric behavior of
the polynomials complements the global convex-hull property of the
Bernstein basis. The exact finite comparisons serve only to separate
the complement from the maximum; the equality case is obtained
directly from monotonicity, strict concavity and the unique maximum of
$R$. Thus the Bernstein argument is independent of the quadratic-form
decomposition in Section~\ref{polysection}.

\section{Sharpness and the case of equality}\label{equality}

In this final section we combine the extremal construction of
Section~\ref{construction} with the polynomial inequality established
in the preceding sections. We prove the sharpness of the estimate,
determine all equality functions and then establish the two corollaries
concerning the comparison function and the variability region.

\begin{proof}[Proof of Theorem~\ref{main}]
By \eqref{reduce} and Proposition~\ref{max}, we obtain
$|\gamma_4(f)|\leq R(\alpha)$ for every $f\in\Kzero$. In view of
\eqref{attain}, the estimate is sharp. We now determine all the
functions for which equality holds.

Suppose that $|\gamma_4(f)|=R(\alpha)$ and apply the normalization of
Section~\ref{reduction} to any representation \eqref{factor} of $f$.
It follows from Proposition~\ref{max} that
\[
 A=\alpha,\qquad I=K=0,\qquad X=1.
\]
In particular, $x=1$. If $\nu$ is the measure of $q$, then
\[
 \int_{\T}|1-\xi|^2\dd\nu(\xi)=2-2\Rea x=0.
\]
Hence $\nu=\delta_1$ and $q(z)=(1+z)/(1-z)$. The equation for $g$ in
\eqref{factor} now gives
\[
 \frac{d}{dz}\log\frac{g(z)}z=\frac{q(z)-1}{z}=\frac2{1-z}.
\]
Since $g'(0)=1$, integration gives $g(z)=z/(1-z)^2$. Thus the Koebe
function as comparison function is forced by equality.

We have $Y=1$ and $L=0$. Further, $F=G$, so each square in
\eqref{loss} must vanish. Substituting the above values in \eqref{bstars},
we find
\[
 B=\frac{735\alpha^2-530\alpha-49+256}{640}=\beta,\qquad J=0.
\]
The first two moments of $\mu$ are consequently real. By
\eqref{exactF}, $\Var_\mu V_{C,1/5}=0$. Here $C=(3-5\alpha)/20$,
and $\ex_\mu V_{C,1/5}=\Ima b+(5/2)\Ima(Ca)=0$. Therefore
\[
 V_{C,1/5}(e^{\ip\theta})
 =2\sin\theta\left(\cos\theta+\frac54 C\right)
 =2\sin\theta(\cos\theta-t)=0
 \qquad(e^{\ip\theta}\in\operatorname{supp}\mu).
\]
Since $-1<t<1$, the support is contained in
$\{1,-1,e^{\ip\theta_0},e^{-\ip\theta_0}\}$, where $\theta_0=\arccos t$.
If the masses at the last two points are $w_1$ and $w_2$, we have
$0=\Ima a=(w_1-w_2)\sin\theta_0$. Thus $w_1=w_2$. The equations for
the total mass and the real moments $a,b$ now coincide with
\eqref{mom12}, with $(s,B,r)=(\alpha,\beta,t)$. By \eqref{genweights},
$\mu=\mu_*$, and all four masses are positive.

It follows that $p=p_*$ and $f'=p_*/(1-z)^2$. The normalization
$f(0)=0$ gives $f=f_*$ in the chosen coordinates. Since $f_*$ has real
Taylor coefficients, conjugation leaves it fixed. Undoing the
normalization gives precisely the rotations of $f_*$. Conversely,
$\gamma_4((f_*)_\eta)=\eta^4R(\alpha)$ for $|\eta|=1$. This completes
the proof.
\end{proof}

The equality analysis in the theorem also settles the question
concerning the associated starlike function, as the following proof
makes explicit.

\begin{proof}[Proof of Corollary~\ref{koebe}]
Since $\CR\subset\Kzero$, the upper estimate follows from
Theorem~\ref{main}. The construction in Section~\ref{construction}
gives $f_*\in\CR$ with $\gamma_4(f_*)=M_4$, proving
\eqref{maxclasses}. The assertion about the comparison function
follows from the equality analysis in the proof of the theorem,
which applies to any representation \eqref{factor}.
\end{proof}

To determine the complete variability region, we use dilations of the
extremal function and the invariance of $\Kzero$ under these dilations
and rotations.

\begin{proof}[Proof of Corollary~\ref{variability}]
The inclusion of the left-hand side of \eqref{region} in the right-hand
side is Theorem~\ref{main}. To prove the reverse inclusion, let
$\lambda\in\mathbb C$ satisfy $0<|\lambda|\leq1$ and put
\[
 f_\lambda(z)=\frac{f_*(\lambda z)}{\lambda},\qquad
 g_\lambda(z)=\frac{k(\lambda z)}{\lambda}.
\]
Then $g_\lambda\in\St$ since
$\Rea\{zg_\lambda'(z)/g_\lambda(z)\}
=\Rea\{(1+\lambda z)/(1-\lambda z)\}>0$. Further,
\[
 \frac{zf_\lambda'(z)}{g_\lambda(z)}=p_*(\lambda z),
\]
whose real part is positive in $\D$. Hence $f_\lambda\in\Kzero$.
For $\lambda=0$, we take $f_0(z)=z$, which also belongs to $\Kzero$.
The logarithmic power series yields
\[
 \gamma_4(f_\lambda)=\lambda^4\gamma_4(f_*)=\lambda^4 M_4.
\]
As $\lambda$ ranges over the closed unit disk, $\lambda^4 M_4$
ranges over the closed disk of radius $M_4$. This proves \eqref{region}.
When $|\lambda|=1$, the corresponding function is a rotation of $f_*$.
Theorem~\ref{main} also shows that all boundary values arise only
from such functions.
\end{proof}

\begin{remark}
The equality case also illustrates why it is necessary to keep track
of the two Herglotz measures separately. The measure of $q$ is a point
mass, whereas the measure of $p$ has four distinct points of support.
In particular, $a_2(f_*)=1+\alpha$ by \eqref{an}. Thus the largest
value of $|\gamma_4|$ occurs at a function for which $|a_2|<2$.
For ease of comparison, we record the approximate values of the
parameters in \eqref{parameters} and \eqref{masses},
\[
 \begin{aligned}
 \alpha &=0.173609813825\ldots,&\qquad \beta&=0.214281201176\ldots,\\
 t&=-0.133246933179\ldots,& w&=0.399960597918\ldots,\\
 w_+&=0.413471369486\ldots,& w_-&=0.186568032595\ldots.
 \end{aligned}
\]
The proof of sharpness uses only their exact expressions.
\end{remark}

The identity \eqref{maxclasses} suggests studying the role of the
Koebe comparison function in higher-order logarithmic coefficient
problems. In particular, it would be interesting to determine for
which other indices $n$ the suprema of $|\gamma_n|$ over $\Kzero$
and $\CR$ coincide. The argument of the present paper depends on the
relation between the third and fourth Herglotz moments, and therefore
does not immediately extend to higher indices.

\enlargethispage{2\baselineskip}

\end{document}